\documentclass[final,1p,10pt,times]{elsarticle}
\usepackage[T1]{fontenc}

\usepackage{amsmath,amssymb,amsfonts,amsthm}
\usepackage{needspace,enumitem,microtype}
\usepackage[hidelinks]{hyperref}

\theoremstyle{plain}
\newtheorem{theorem}{Theorem}[section]
\newtheorem{proposition}[theorem]{Proposition}
\newtheorem{lemma}[theorem]{Lemma}
\newtheorem{corollary}[theorem]{Corollary}
\theoremstyle{definition}
\newtheorem{example}{Example}[section]
\theoremstyle{remark}
\newtheorem{remark}{Remark}[section]
\numberwithin{equation}{section}

\newcommand{\bbn}{\mathbb{N}}
\newcommand{\bbz}{\mathbb{Z}}
\newcommand{\NN}{\mathbb{N}_0}
\newcommand{\1}{\mathbf{1}}
\newcommand{\Atom}[1]{A(#1)}
\DeclareMathOperator{\Ap}{Ap}

\allowdisplaybreaks[1]
\makeatletter
\renewcommand\normalsize{\@setfontsize\normalsize{9.73pt}{10.4pt}%
	\abovedisplayskip 8pt plus2pt minus4pt
	\abovedisplayshortskip 0pt plus2pt
	\belowdisplayshortskip 5pt plus2pt minus3pt
	\belowdisplayskip\abovedisplayskip\let\@listi\@listI}
\def\ps@pprintTitle{\let\@oddhead\@empty\let\@evenhead\@empty\let\@oddfoot\@empty\let\@evenfoot\@empty}
\normalsize\makeatother
\DeclareMathSizes{9.73}{9.4}{6.58}{4.7}
\begin{document}
	
	\begin{frontmatter}
		
		\title{Euler-Type partition identities with periodic sets of parts}
		
		\author{Metin Can Aydemir}
		\ead{can.aydemir@bilkent.edu.tr}
		\address{Department of Mathematics, Bilkent University, 06800 Ankara, T\"urkiye}
		
		\begin{abstract}
			For $S\subseteq\bbn$ and $0\in T\subseteq\NN$, let $p(S,n)$ denote the number of partitions of $n$ into parts from $S$ and $p_T(n)$ the number of partitions of $n$ with multiplicities in $T$. We call $S$ admissible if there exists a set $T$ such that $p(S,n)=p_T(n)$ for all $n\geq0$. We prove that every admissible set $S$ of period $M$ is a union of the classes $\{m\geq1:\gcd(m,M)=d\}$ for $d\mid M$. We give a complete classification of admissible sets modulo $p^k$, $p^kq$, $p^kq^2$ and $pqr$, where $p,q,r$ are distinct primes and $k\geq1$. As an example, the number of partitions of $n$ into parts neither divisible by $9$ nor congruent to $\pm2$ modulo $12$ equals the number in which every part present occurs $1,4,5,6,7,8,11$ or $12$ times.
		\end{abstract}
		
		\begin{keyword}
			partition identities \sep Euler's partition theorem \sep multiplicities \sep numerical sets \sep cyclotomic polynomials
			\MSC[2020] 11P84 \sep 05A17 \sep 11A25 \sep 20M14
		\end{keyword}
		
	\end{frontmatter}
	
	\section{Introduction}
	
	Euler's partition theorem states that the number of partitions of $n$ into odd parts equals the number of partitions of $n$ into distinct parts.
	
	Let $\bbn=\{1,2,\ldots\}$ and $\NN=\bbn\cup\{0\}$. For $S\subseteq\bbn$ and $0\in T\subseteq\NN$, let $p(S,n)$ and $p_T(n)$ denote the numbers of partitions of $n$ with parts in $S$ and with multiplicities in $T$, respectively. We call $S$ admissible if there exists a set $T$ such that
	\begin{equation}\label{eq:identity}
		p(S,n)=p_T(n)\qquad(n\geq0).
	\end{equation}
	We write $I_d=\{0,\ldots,d-1\}$ and $[d]_x=1+x+\cdots+x^{d-1}$. Glaisher \cite{Glaisher} generalized Euler's theorem by proving \eqref{eq:identity} for $S=\bbn\setminus r\bbn$ and $T=I_r$, $r\geq2$. Xiong and Keith \cite{XiongKeith} gave a refinement. Andrews \cite{Andrews} for $r=2$ and Subbarao \cite{Subbarao} for $r\geq2$ showed that
	$$\prod_{m\in S}\frac1{1-x^m}=\prod_{m\in A}[r]_{x^m}$$
	if and only if $rA\subseteq A$ and $S=A\setminus rA$. Such pairs $(A,S)$ are called Euler pairs of order $r$. More general restrictions were considered by Moore \cite{Moore1,Moore2,Moore3} and Andrews \cite[Chap. 8]{AndrewsBook}.
	
	For $a,b\in\bbn$, Holroyd \cite[Theorem 1]{Holroyd} proved \eqref{eq:identity} for $S=a\bbn\cup b\bbn$ and $T=\langle a,b\rangle=\{ai+bj:i,j\in\NN\}$. The case $(a,b)=(2,3)$ is MacMahon's theorem \cite{MacMahon} in conjugate form, since $\langle2,3\rangle=\NN\setminus\{1\}$. For extensions and bijective proofs see \cite{AndrewsMac,SubbaraoMac,FuSellers}.
	
	For $b\geq1$ and $d\geq2$ we write $S(b,d)=b\bbn\setminus bd\bbn$, with $S(b,\infty)=b\bbn$, $[\infty]_x=1/(1-x)$. Chen \cite[Theorem 2.1]{Chen} obtained \eqref{eq:identity} for finite disjoint unions $S=\bigsqcup_i S(b_i,d_i)$ when the sums $\sum_i b_i j_i$, $0\leq j_i<d_i$, are distinct. These sums form $T$.
	
	It is natural to ask which unions of residue classes modulo $M$ are admissible. We first give a necessary condition valid for every $M$.
	
	For $d\mid M$ let $\mathcal O_{M,d}=\{m\in\bbn:\gcd(m,M)=d\}$ be the corresponding gcd class.
	\begin{theorem}\label{mainthm}
		Every admissible set $S$ of period $M$ is a union of gcd classes. More precisely,
		\begin{equation}\label{eq:gcd}
			S=\bigcup_{\substack{d\mid M\\d\in S}}\mathcal O_{M,d}.
		\end{equation}
	\end{theorem}
	
	For instance, the classes $\pm1\pmod5$ alone give an inadmissible set, whereas $\pm1,\pm2\pmod5$ give an admissible set by Glaisher's theorem. The converse of Theorem \ref{mainthm} fails for $S=\mathcal O_{6,1}$. Indeed, \eqref{eq:identity} at $n=1$ forces $1\in T$. Thus $p_T(3)$ counts both $3$ and $2+1$, whereas $p(S,3)=1$.
	
	With $\mu$ the M\"obius function and $\1_S$ the indicator of $S$, we put $\mu_S(m)=\sum_{d\mid m}\mu(m/d)\1_S(d)$ and $H_T(x)=\sum_{j\in T}x^j$. By M\"obius inversion, \eqref{eq:gcd} is equivalent to $\mu_S(m)=0$ for $m\nmid M$. In this case \eqref{eq:identity} holds if and only if
	\begin{equation}\label{eq:finite}
		H_T(x)=\prod_{d\mid M}(1-x^d)^{-\mu_S(d)}.
	\end{equation}
	Hence $S$ is admissible precisely when the coefficients in \eqref{eq:finite} are zero or one. Then $T$ is unique, and finite if and only if $M\notin S$. We prove these assertions and deduce Theorem \ref{mainthm} from a result on the growth of Euler products in Section \ref{sec:periodic}.
	
	We now classify admissible sets modulo $p^k$, $p^kq$, $p^kq^2$ and $pqr$, where $p,q,r$ are distinct primes and $k\geq1$. We write $U+V=\{u+v:u\in U,v\in V\}$ and $aU=\{au:u\in U\}$. An empty sum of sets is $\{0\}$.
	
	\begin{theorem}\label{thm:small}
		\leavevmode
		\begin{enumerate}[label=\textup{(\roman*)},leftmargin=*,topsep=0pt]
			\item Every union $S$ of gcd classes modulo $p^k$ is admissible. The corresponding set $T$ consists of the integers $m\geq0$ whose $i$th base-$p$ digit is zero whenever $0\leq i<k$ and $p^i\notin S$, with the additional restriction $m<p^k$ if $p^k\notin S$. The units digit has index zero.
			\item A union $S$ of gcd classes modulo $p^kq$ is admissible if and only if
			$$p^i\in S,\quad p^iq\notin S\quad\Longrightarrow\quad p^j\in S
			\qquad(0\leq i<j\leq k).$$
			Here $t$ is the least $i<k$ with $p^i\in S$ and $p^iq\notin S$, or $t=k$ if no such $i$ exists. If $u_i=1$ for $i<t$ with $p^i\in S$ and $u_i=q$ otherwise, then
			$$T=\sum_{\substack{0\leq i<k\\p^iq\in S}}u_ip^i I_p
			+\1_S(p^t)p^t I_q+\1_S(p^kq)p^kq\NN.$$
		\end{enumerate}
	\end{theorem}
	
	All identities in Theorem \ref{thm:small} follow from Chen's construction, as do those for a product of three distinct primes (Proposition \ref{prop:pqr}). The least modulus admitting an exception is $36$ (Section \ref{sec:periodic}).
	
	\begin{example}\label{ex:identity36}
		The number of partitions of $n$ into parts neither divisible by $9$ nor congruent to $\pm2$ modulo $12$ equals the number in which each part occurs $0,1,4,5,6,7,8,11$ or $12$ times. For $n=6$ the two lists are
		\begin{align*}
			&6,\quad5+1,\quad4+1+1,\quad3+3,\quad3+1+1+1,\quad1+1+1+1+1+1,\\
			&6,\quad5+1,\quad4+2,\quad3+2+1,\quad2+1+1+1+1,\quad1+1+1+1+1+1.
		\end{align*}
	\end{example}
	
	For $M=p^kq^\ell$ we identify a union $S$ of gcd classes with its array $E=(e_{ij})$, where $e_{ij}=\1_S(p^iq^j)$, $0\leq i\leq k$, $0\leq j\leq\ell$. By Theorem \ref{thm:small}(ii), a two-column array is admissible if and only if every row below a row $10$ begins with one. For three columns admissibility may depend on the primes (Example \ref{ex:square}).
	
	A numerical set is a subset $U$ of $\NN$ containing zero and all sufficiently large integers. Its atom monoid is $\Atom{U}=\{s\in\NN:s+U\subseteq U\}$. For a binary string $v=v_0\cdots v_{m-1}$ we put
	\begin{equation}\label{eq:digits}
		D_v=\sum_{i=0}^{m-1}q^{1-v_i}p^i I_p,\qquad T_v=D_v+p^m\NN.
	\end{equation}
	We write $\mathcal B(v)$ for the condition
	$$\left\lfloor\frac{p^m}q\right\rfloor,\ \left\lceil\frac{p^m}q\right\rceil\in\Atom{T_v}.$$
	
	To test $s\in\Atom{T_v}$, we start with $\{s\}$ and read $v$ from left to right. At digit $v_i$ we write each integer as $a\rho+pu$, where $a=q^{1-v_i}$ and $0\leq\rho<p$. Each integer contributes $u$ to the next set and also $u+a$ if $\rho\ne0$. Then $s\in\Atom{T_v}$ if and only if no negative integer occurs (Example \ref{ex:72}).
	
	Indeed, for $a=q^{1-v_0}$ we have $T_{v_0v'}=aI_p+pT_{v'}$. Adding $a\rho+pu$ to $aj+pz$ replaces $z$ by $z+u$ or $z+u+a$ according as $j+\rho<p$ or $j+\rho\geq p$. The empty string gives $T_v=\NN$.
	
	\needspace{6\baselineskip}
	\begin{theorem}\label{thm:pkq2}
		Let $S$ be a union of gcd classes modulo $p^kq^2$ and let $E$ be its array. Admissibility is unchanged if we set $e_{k2}=0$ and successively delete a weakly increasing first row or first column until only one row or one column remains or neither deletion is possible.
		
		If one row or one column remains, $S$ is admissible. If two columns and at least two rows remain, $S$ is inadmissible. Otherwise, we write the remaining rows as $(a_i,b_i,c_i)$, $0\leq i\leq n$, and put $h=\min\{i:c_i=0\}$.
		\begin{enumerate}[label=\textup{(\roman*)},leftmargin=*]
			\item If the first row is $100$, the array is inadmissible.
			\item If the first row is $010$ or $110$, the array is admissible if and only if
			$$b_0=\cdots=b_n=a_n=1,\qquad q^2\in\Atom{T_{a_0\cdots a_{n-1}}}.$$
			\item If the first row is $101$, let
			$$r=\min\{i:a_i=0\},\quad R=p^r,\quad v=b_0\cdots b_{r-1}.$$
			If $h\geq r$, the array is admissible if and only if $\mathcal B(v)$ holds and the array obtained by deleting the first $r$ rows is admissible.
			
			If $h<r$, admissibility requires $\mathcal B(v)$ and $b_h=\cdots=b_n=a_n=1$. When these conditions hold, let $w=a_r\cdots a_{n-1}$, $L=p^hq^2$ and
			\begin{equation}\label{cl:heads}
				d_u=\min\{s+qa:0\leq s<q,\ a\in D_v,\ s+qa\equiv u\pmod R\}.
			\end{equation}
			Then the array is admissible if and only if
			\begin{equation}\label{cl:carries}
				\lambda_u=\frac{d_u+L-d_{u+L}}R\in\Atom{T_w}\qquad(0\leq u<R),
			\end{equation}
			where subscripts are taken modulo $R$.
		\end{enumerate}
	\end{theorem}
	
	Since $D_v$ represents each class modulo $R$ once, each minimum in \eqref{cl:heads} is over $q$ integers. We can test \eqref{cl:carries} without computing the $d_u$. Indeed, for $X=I_q+qT_v$ the digit argument gives
	\begin{equation}\label{eq:blocktest}
		s\in\Atom{X}\quad\Longleftrightarrow\quad
		\lfloor s/q\rfloor,\ \lceil s/q\rceil\in\Atom{T_v}.
	\end{equation}
	Thus $\mathcal B(v)$ means $R\in\Atom{X}$. Under the hypotheses preceding \eqref{cl:heads} we put
	\begin{align*}
		\lambda_-&=\max\{j\in\NN:L-jR\in\Atom{X}\},\\
		\lambda_+&=\min\{j\in\NN:jR-L\in\Atom{X}\}.
	\end{align*}
	By Lemma \ref{lem:interval}, $\lambda_+-\lambda_-\leq q$ and \eqref{cl:carries} is equivalent to
	\begin{equation}\label{eq:criterion}
		\{\lambda_-,\lambda_-+1,\ldots,\lambda_+\}\subseteq\Atom{T_w}.
	\end{equation}
	Using \eqref{eq:blocktest}, we search downwards from $\lfloor L/R\rfloor$ for $\lambda_-$ and upwards from $\lceil L/R\rceil$ for $\lambda_+$. Thus \eqref{eq:criterion} involves at most $q+1$ integers.
	
	\begin{example}\label{ex:144}
		For $p=2$ and $q=3$ we consider the array
		$$\begin{pmatrix}
			1&0&1\\
			1&1&\delta\\
			1&1&0\\
			0&1&0\\
			1&1&0
		\end{pmatrix}$$
		where $\delta=0,1$. Here $r=3$, $R=8$, $h=1+\delta$, $v=011$, $w=0$ and $T_v=T_w=\NN\setminus\{1\}$. By \eqref{eq:blocktest}, $8\in\Atom{X}=\{0,6,7,\ldots\}$, so $\mathcal B(v)$ holds. Since $8\nmid L$,
		$$\lambda_-=\left\lfloor\frac{L-6}{8}\right\rfloor,\qquad
		\lambda_+=\left\lceil\frac{L+6}{8}\right\rceil.$$
		For $L=18$ and $36$ the sets in \eqref{eq:criterion} are $\{1,2,3\}$ and $\{3,4,5,6\}$, respectively. Only the latter is contained in $\Atom{T_w}$. Hence the array is admissible modulo $144$ precisely when $\delta=1$.
	\end{example}
	
	We call a three-column array with last entry zero reduced if it has at least two rows and neither deletion is possible. For $0<s\in\Atom{N}$ let $\mathcal A_s(N)=N\setminus(s+N)$ be the Ap\'ery set of $N$ with respect to $s$.
	
	For a single column Theorem \ref{thm:small}(i) gives $T$, and for a row we interchange $p,q$. A single zero gives $T=\{0\}$. In Theorem \ref{thm:pkq2} we put $N=T_{a_0\cdots a_{n-1}}$ in (ii) and $N=\{d_0,\ldots,d_{R-1}\}+RT_w$ in (iii) with $h<r$. In both cases $L=p^hq^2$ and
	\begin{equation}\label{eq:mult}
		T=\mathcal A_L(N)+\sum_{\substack{h<i<n\\c_i=1}}p^iq^2 I_p.
	\end{equation}
	
	We now reverse the deletions. If $T'$ corresponds to the remaining array, restoring the first $r$ rows in (iii) with $h\geq r$ gives $T=\{d_0,\ldots,d_{R-1}\}+RT'$ by \eqref{cl:heads}. A weakly increasing first row gives $T=q^J I_p+pT'$ if its first one is in column $J$, and $T=pT'$ for a zero row. For a column the roles of $p,q$ are interchanged. Finally, we add $M\NN$ if the original lower right entry was one.
	
	\begin{example}\label{ex:72}
		For $M=2^3\cdot3^2=72$ let
		$$S_0=\bigcup_{d\in\{1,3,6,8,12,24\}}\mathcal O_{72,d},
		\qquad S_1=S_0\cup\mathcal O_{72,2}.$$
		For $\delta=0,1$ the rows of $S_\delta$ are $110,\delta10,010,110$. By Theorem \ref{thm:pkq2}(ii), $S_\delta$ is admissible if and only if $9\in\Atom{T_{1\delta0}}$. Since $9=1+2\cdot4$, the first digit gives $4,5$. Continuing in this way, we obtain
		\begin{align*}
			100:\quad \{9\}&\longrightarrow\{4,5\}\longrightarrow\{1,2,4\}\longrightarrow\{-1,1,2\},\\
			110:\quad \{9\}&\longrightarrow\{4,5\}\longrightarrow\{2,3\}\longrightarrow\{0,1,3\}.
		\end{align*}
		Thus $S_0$ is inadmissible and $S_1$ is admissible. Since $T_{110}=\{0,1,2,3\}\cup\{8,9,\ldots\}$ by \eqref{eq:digits}, \eqref{eq:mult} gives
		$$T=\mathcal A_9(T_{110})=\{0,1,2,3,8,13,14,15,16\}.$$
	\end{example}
	
	The proof of Theorem \ref{thm:pkq2} in Section \ref{sec:three} uses the implication
	$$\frac{H_N(x)}{[p]_{x^L}}\geq0\quad\Longrightarrow\quad L\in\Atom{N}$$
	for the numerical sets of Section \ref{sec:num}. It fails for four columns (Remark \ref{rem:q3}). Corollary \ref{cor:extreme} gives criteria independent of the primes in each of the ranges $q>p^k$ and $p>q(q-1)$. Proposition \ref{prop:coprime} treats relatively prime bases.
	
	For $(p,q)=(2,3)$ we obtain the following counts.
	$$\begin{array}{l|rrrrr}
		M&36&72&144&288&576\\ \hline
		\text{Admissible}&232&1080&4776&20502&86466\\
		\text{Outside Chen's construction}&4&36&212&1114&5614\\
		\text{Case (iii) with }h<r&0&0&4&28&156
	\end{array}$$
	We count each array with last entry zero twice. The second row counts arrays reducing to three columns and at least two rows (Proposition \ref{prop:blocks}), and the last counts those then in (iii) with $h<r$ (Example \ref{ex:144}).
	
	\section{Periodic sets of parts}\label{sec:periodic}
	
	We compare series coefficientwise and call a series binary if its coefficients are zero or one. We write $\operatorname{supp}F=\{n:[x^n]F\ne0\}$ and let $\1_{\mathcal P}$ be the indicator of $\mathcal P$. A polynomial $P$ is reciprocal if $P(x)=x^{\deg P}P(1/x)$.
	
	For a bounded arithmetic function $b$ we put
	$$f(n)=\sum_{d\mid n}\mu(n/d)b(d),\qquad F_b(x)=\prod_{n\geq1}(1-x^n)^{-f(n)},$$
	where each factor has constant term one and is identically one if $f(n)=0$. Writing $F_S=F_{\1_S}$, we obtain by M\"obius inversion
	$$\sum_{n\geq0}p(S,n)x^n=\prod_{m\geq1}F_S(x^m),\qquad
	\sum_{n\geq0}p_T(n)x^n=\prod_{m\geq1}H_T(x^m).$$
	If $F_S$ and $H_T$ first differ at $x^j$, so do the products. Thus \eqref{eq:identity} is equivalent to $F_S=H_T$ and $T$ is unique.
	
	\begin{theorem}\label{thm:product}
		Let $b$ be a complex-valued function of period $M$. The coefficients of $F_b$ are polynomially bounded if and only if $b(n)=b(\gcd(n,M))$ for all $n$, or equivalently $f(n)=0$ for $n\nmid M$.
	\end{theorem}
	\begin{proof}
		By inversion $b(n)=\sum_{d\mid n}f(d)$. Restricting the sum to $d\mid M$ gives $b(\gcd(n,M))$, proving the last equivalence. In this case the product is finite and $F_b(x)\ll(1-|x|)^{-\alpha}$ for some $\alpha$, since $|\arg(1-x^d)|<\pi/2$ in the unit disk. Cauchy's estimate gives the required bound.
		
		Conversely, suppose $[x^n]F_b=O(n^\alpha)$, $\alpha\in\NN$. Since $f(n)\ll n$,
		$$\log F_b(x)=-\sum_{d\geq1}f(d)\log(1-x^d)=\sum_{n\geq1}c_nx^n$$
		converges absolutely for $|x|<1$. Since $|[x^n]F_b|\leq A\binom{n+\alpha}{\alpha}$ for some $A\geq1$, we have $|F_b(x)|\leq A(1-R)^{-\alpha-1}$ on $|x|=R<1$. Hence
		$$\Re\log F_b(x)\leq C-(\alpha+1)\log(1-R)=:K_R,$$
		where $C=\log A$. For $n\geq1$ the $n$th Fourier coefficient of $K_R-\Re\log F_b(Re^{i\theta})$ is $-c_nR^n/2$. Since this function is nonnegative with mean $K_R$, we have $|c_n|R^n\leq2K_R$. Thus for $R=e^{-1/n}$,
		$$c_n=\frac1n\sum_{d\mid n}df(d)=\sum_{d\mid n}b(d)\rho(n/d)\ll\log(n+1),\quad
		\rho(m)=\frac1m\prod_{\substack{\ell\mid m\\\ell\ {\rm prime}}}(1-\ell).$$
		
		For squarefree $D$ with all prime factors exceeding $M$, let $b_D(m)=\sum_{d\mid D}\rho(D/d)b(md)$. For $m\leq M$ we have $c_{mD}=\sum_{a\mid m}\rho(m/a)b_D(a)$ by multiplicativity of $\rho$. By induction and periodicity, $b_D(m)\ll_{b,M}\log(D+1)$ for all $m$. For a character $\chi$ of $G=(\bbz/M\bbz)^\times$ we put $b_\chi(m)=\sum_{u\in G}\overline{\chi(u)}b(um)$. Then
		$$b_\chi(m)\prod_{\substack{\ell\mid D\\\ell\ {\rm prime}}}
		\left(\chi(\ell)-1+\frac1\ell\right)
		=\sum_{u\in G}\overline{\chi(u)}b_D(um)\ll_{b,M}\log(D+1).$$
		If $\chi$ is nonprincipal, then $\sum_{u\in G}\chi(u)=0$ and $\chi(1)=1$, so $\Re\chi(u)<0$ for some $u$. For all sufficiently large primes $\ell>M$ in this class, the corresponding factor has modulus at least $1+\delta$ for some $\delta>0$. We denote these primes by $\ell_1<\ell_2<\cdots$. Since $\sum_i1/\ell_i=\infty$, we have $\ell_j\leq j^2$ infinitely often. Taking $D=\ell_1\cdots\ell_j$ for these $j$ gives $|b_\chi(m)|(1+\delta)^j\ll_{b,M}j\log j$, whence $b_\chi(m)=0$. Thus $b(um)=b(m)$ for every $u\in G$ by orthogonality. If $d=\gcd(m,M)$, then $m/d$ modulo $M/d$ lifts to a unit $u$ modulo $M$, so $b(m)=b(ud)=b(d)$.
	\end{proof}
	
	\begin{proof}[Proof of Theorem \ref{mainthm}]
		Since $F_S=H_T$ is binary, Theorem \ref{thm:product} applies to $b=\1_S$.
	\end{proof}
	
	For a union of gcd classes we have $f(m)=\mu_S(m)=0$ for $m\nmid M$, giving \eqref{eq:finite}. Suppose \eqref{eq:identity} holds and $S$ has period $M$. Since $\sum_{d\mid M}\mu_S(d)=\1_S(M)$, letting $x\to1^-$ in \eqref{eq:finite} shows that $T$ is finite if and only if $M\notin S$. All poles of $F_S$ are $M$th roots of unity and are simple since $|H_T(x)|\leq(1-|x|)^{-1}$. Thus $(1-x^M)^{\1_S(M)}F_S$ is a polynomial and $T$ is eventually periodic.
	
	Under \eqref{eq:identity}, the set $\NN\setminus T$ is clean in the sense of Stanley \cite[Sections 3 and 4.1]{Stanley} if $H_T$ is a quotient of products of cyclotomic polynomials. This condition and eventual periodicity of $T$ are both equivalent to periodicity of $S$.
	
	If $T$ is eventually periodic, $P=(1-x^b)H_T$ is a polynomial for some $b\geq1$. Since $H_T=F_S$ and $\log F_S$ converges in the unit disk, $P$ has no zero there. By Kronecker's theorem the zeros of the monic integral polynomial $P^*(x):=x^{\deg P}P(1/x)$ are roots of unity. Indeed, raising all the zeros to the same positive integral power gives monic integral polynomials of bounded degree and coefficients, so each nonzero root has only finitely many distinct powers. Thus $\NN\setminus T$ is clean.
	
	Finally, if $\NN\setminus T$ is clean, cyclotomic factorization gives $H_T=\prod_{d\mid L}(1-x^d)^{-u_d}$ with $u_d\in\bbz$. The exponents are unique by comparison at the first index where they differ. Hence $F_S=H_T$ gives $\1_S(m)=\sum_{d\mid\gcd(m,L)}u_d$, so $S$ has period $L$.
	
	For arrays modulo $M=p^kq^\ell$, $k,\ell\geq0$, we allow coprime bases $p,q\geq2$ (Proposition \ref{prop:coprime}). An array $E$ determines $S$ by $\1_S(m)=e_{ij}$, where $i\leq k$ and $j\leq\ell$ are maximal with $p^iq^j\mid m$. With $e_{ij}=0$ for negative indices, $\1_S(m)=\sum_{p^iq^j\mid\gcd(m,M)}\Delta e_{ij}$ gives
	\begin{equation}\label{eq:array}
		F_E(x):=F_S(x)=\prod_{i=0}^k\prod_{j=0}^\ell(1-x^{p^iq^j})^{-\Delta e_{ij}},
	\end{equation}
	where $\Delta e_{ij}=e_{ij}-e_{i-1,j}-e_{i,j-1}+e_{i-1,j-1}$. Admissibility of $E$ means that $F_E$ is binary.
	
	\begin{lemma}\label{fd:corner}
		Changing $e_{k\ell}$ does not affect admissibility.
	\end{lemma}
	\begin{proof}
		By \eqref{eq:array} the two series are $P$ and $P/(1-x^M)$, respectively, for $e_{k\ell}=0,1$. If either is binary, $P$ is a polynomial by the preceding argument. We write $c_i=e_{i\ell}$, $d_j=e_{kj}$ for $i<k$, $j<\ell$ and put
		$$P_i=[p]_{x^{p^i}},\quad Q_j=[q]_{x^{q^j}},\quad
		\Psi_{ij}=\Psi(x^{p^iq^j}),\quad \Psi(x)=\frac{[p]_{x^q}}{[p]_x}=\frac{[q]_{x^p}}{[q]_x}.$$
		Raising to the power $q$ permutes the $p$th roots of unity, so $\Psi$ is a polynomial. For prime $p,q$, $\Psi_{ij}=\Phi_{p^{i+1}q^{j+1}}$, where $\Phi_m$ is the $m$th cyclotomic polynomial. By telescoping, $[M]_x$ is the product of all $P_i,Q_j,\Psi_{ij}$, which are therefore pairwise coprime. Applying this factorization in \eqref{eq:array} gives
		\begin{equation}\label{fd:cyclotomic}
			P=\prod_{i<k}P_i^{c_i}\prod_{j<\ell}Q_j^{d_j}
			\prod_{i<k,\,j<\ell}\Psi_{ij}^{c_i+d_j-e_{ij}}.
		\end{equation}
		Consequently $PQ=[M]_x C$, where
		\begin{align*}
			Q(x)&=\prod_{\substack{i<k\\c_i=0}}[p]_{x^{p^iq^\ell}}\prod_{\substack{j<\ell\\d_j=0}}[q]_{x^{p^kq^j}},\\
			C(x)&=\prod_{\substack{i<k,\,j<\ell\\e_{ij}=0}}\Psi_{ij}.
		\end{align*}
		
		If $P/(1-x^M)$ is binary, so is $P$ below degree $M$. By \eqref{fd:cyclotomic}, $P$ is reciprocal and $\deg P\leq M-1+\deg C\leq M-1+(p^k-1)(q^\ell-1)<2M$. By reciprocity the remaining coefficients are also zero or one.
		
		Conversely, if $P$ is binary, then $PQ\equiv[M]_x\pmod{x^M-1}$ as $C(1)=1$. Since $Q\geq0$ and $Q(0)=1$, each residue occurs at most once in $P$, so $P/(1-x^M)$ is binary.
	\end{proof}
	
	For either value of $e_{k\ell}$ we put
	\begin{equation}\label{eq:completion}
		H(x)=\frac{C(x)}{1-x}=\frac{F_E(x)Q(x)}{(1-x^M)^{1-e_{k\ell}}}.
	\end{equation}
	\begin{proposition}\label{prop:positive}
		For $M=p^kq^\ell$, $E$ is admissible if and only if $F_E\geq0$. Then $H$ is binary and $H/B\geq0$ for each displayed factor $B$ of $Q$.
	\end{proposition}
	\begin{proof}
		If $F_E\geq0$, then $0\leq F_E\leq H$ by \eqref{eq:completion}. Writing $h_j=[x^j]H$, with $h_j=0$ for $j<0$, we obtain $h_j+h_{\deg C-1-j}=1$ since $C$ is reciprocal and $C(1)=1$. Thus $H$ and $F_E$ are binary, with $h_j=1$ for $j\geq\deg C$. The last assertion follows from \eqref{eq:completion}.
	\end{proof}
	
	\begin{theorem}\label{fd:propagation}
		Let $E$ be admissible for $p^kq^\ell$ with $e_{k\ell}=0$, and suppose $e_{hj}=1$ for some $h<k$, $j<\ell$. If $e_{h\ell}=0$, then $e_{kj}=1$ and $p^m\leq q^r$, where
		$$m=\#\{i:h<i<k,\ e_{ij}=0\},\quad r=\#\{t:j<t<\ell,\ e_{ht}=1\}.$$
		In particular, if $e_{hj}$ is the last one in its row, then $e_{ij}=1$ for all $i>h$. If $e_{kj}=0$, the same conclusions hold for $E^\top$ with $p,q$ interchanged.
	\end{theorem}
	\begin{proof}
		If $e_{h\ell}=0$, \eqref{fd:cyclotomic} gives $e_{kj}=1$ as $F_E$ is a polynomial. Let $d=p^{h+1}q^j$ and
		$$J(x)=\frac{H(x)}{[p]_{x^{p^hq^\ell}}},\qquad
		G(x)=\prod_{\substack{j<t<\ell\\e_{ht}=1}}[q]_{x^{p^{h+1}q^t}}.$$
		By Proposition \ref{prop:positive}, $0\leq J\leq H$, so $J$ is binary. Thus the coefficients of
		$$J_1(x)=(1-x^d)G(x)J(x)
		=\frac{[d]_x G(x)C(x)}{P_h\prod_{t<\ell}\Psi_{ht}}$$
		are bounded in absolute value by $G(1)=q^r$. The factor $[d]_x$ cancels $P_h$ and $\Psi_{ht}$ for $t<j$. For $t>j$, $\Psi_{ht}$ divides $G$ or $C$ according as $e_{ht}=1$ or $0$. Only $\Psi_{hj}$ remains in the denominator since $e_{hj}=1$.
		
		Each $i$ counted by $m$ contributes $\Psi_{ij}$ to the reduced numerator. At a root $\zeta$ of $\Psi_{hj}$, $\zeta^{p^hq^j}$ has order $ab$ with $a\mid p$, $b\mid q$ and $a,b>1$. Thus $\theta=\zeta^{p^iq^j}$ has order $b$. For $u>0$ with $pu\equiv1\pmod q$ we get $\Psi(\theta)=p/[p]_\theta=p[u]_{\theta^p}$. Since the roots are simple, $\Psi_{ij}\equiv p[u]_{x^{p^{i+1}q^j}}\pmod{\Psi_{hj}}$. Hence $J_1=U+p^mV/\Psi_{hj}$ with $U,V\in\bbz[x]$. Since $J_1$ is not a polynomial, some nonzero coefficient beyond $\deg U$ is divisible by $p^m$, giving $p^m\leq q^r$.
	\end{proof}
	
	\begin{proposition}\label{prop:delete}
		Admissibility is preserved if we set the lower right entry equal to zero and then delete weakly increasing first rows or first columns in any order. A single row or column is admissible. If two columns and at least two rows remain and neither deletion is possible, the array is inadmissible.
	\end{proposition}
	\begin{proof}
		By Lemma \ref{fd:corner} we may assume $e_{k\ell}=0$. Deleting a weakly increasing first row with first one in column $J$ gives an array $E'$ with
		$$F_E(x)=[p]_{x^{q^J}}F_{E'}(x^p)$$
		by \eqref{eq:array}. Since the exponents of the first factor are distinct modulo $p$, $F_E$ is binary if and only if $F_{E'}$ is binary. For a zero row we simply have $F_E(x)=F_{E'}(x^p)$. The column case follows by symmetry, and a single row or column reduces to one entry.
		
		For two columns, the only first row that cannot be deleted is $10$. If the array is admissible, Theorem \ref{fd:propagation} then forces the first column to consist of ones, so this column can be deleted.
	\end{proof}
	
	\begin{proof}[Proof of Theorem \ref{thm:small}]
		For $M=p^k$ successive row deletions in Proposition \ref{prop:delete} contribute $p^i I_p$ for $i<k$ with $p^i\in S$, and the last entry contributes $\1_S(p^k)p^k\NN$. Uniqueness of the base-$p$ expansion gives (i).
		
		For $M=p^kq$ we may take $e_{k1}=0$ by Lemma \ref{fd:corner}. Necessity follows from Theorem \ref{fd:propagation}. Conversely, the first $t$ rows are weakly increasing, so deleting them contributes $u_i p^i I_p$ for $i<t$ with $p^iq\in S$. The first column now consists of ones if $t<k$ and is a single entry otherwise. Its deletion contributes $\1_S(p^t)p^t I_q$. Part (i) gives the terms with $t\leq i<k$, and restoring $e_{k1}$ adds $\1_S(p^kq)p^kq\NN$.
	\end{proof}
	
	We now return to distinct primes $p,q$. For any $I\subseteq\NN$, the set $\{m\geq1:v_p(m)\in I\}$ is admissible, where $v_p(m)$ is the exponent of $p$ in $m$. Its multiplicities have base-$p$ digits zero outside $I$. This follows by applying (i) to $I\cap I_k$ and letting $k$ tend to infinity coefficientwise. In particular, there are uncountably many admissible sets.
	
	\begin{remark}\label{rem:complement}
		A set $S$ of period $M$ and its complement in $\bbn$ are both admissible if and only if, for some strictly increasing chain $1=d_0\mid d_1\mid\cdots\mid d_m=M$, $S$ is a union of some of the sets
		$$d_i\bbn\setminus d_{i+1}\bbn\quad(0\leq i<m),\qquad M\bbn.$$
		Indeed, the unique expansion $n=\sum_{i<m}j_id_i+zM$, $0\leq j_i<d_{i+1}/d_i$, $z\in\NN$, gives Chen's construction for both sets. Conversely, their multiplicity sets satisfy $H_TH_{T'}=1/(1-x)$, so every $n\geq0$ is uniquely $t+t'$ with $t\in T$, $t'\in T'$. By de Bruijn's theorem \cite{deBruijn} (see also \cite{Long}),
		$$H_T(x)=\prod_{i\in I}\frac{1-x^{d_{i+1}}}{1-x^{d_i}}$$
		for some $I\subseteq\NN$ and infinite strictly increasing chain $1=d_0\mid d_1\mid\cdots$. Thus $S$ is the union of the corresponding differences. Whenever membership in $I$ changes at $i$, the exponent of $1-x^{d_i}$ is nonzero, so $d_i\mid M$ by \eqref{eq:finite}. These divisors together with $1$ and $M$ give the required chain.
	\end{remark}
	
	Theorem \ref{thm:small} gives $2^{k+1}$ admissible sets modulo $p^k$. Modulo $p^kq$, separating arrays with no row $10$ from those with first $10$ in row $i$ gives
	$$3^{k+1}+\sum_{i=0}^k3^i2^{k-i}=2\cdot3^{k+1}-2^{k+1}.$$
	
	\begin{proposition}\label{prop:blocks}
		The array $E$ can be reduced to one row or one column by deleting weakly increasing first rows and columns if and only if $S$ is a finite disjoint union of sets $S(b,d)$, allowing the empty union.
	\end{proposition}
	\begin{proof}
		If $E$ reduces to a single row or column, further deletions leave one entry. Reversing a row deletion multiplies the remaining parts by $p$ and possibly adjoins the disjoint block $S(q^J,p)$. The analogous statement for columns proves one direction.
		
		Conversely, suppose $S$ is such a union and $k,\ell>0$. If neither deletion is possible, then $p^i,q^j\in S$ and $p^{i'},q^{j'}\notin S$ for some $i<i'$, $j<j'$. The block $S(b,d)$ containing $p^i$ has $b\mid p^i$, $d\ne\infty$ and $bd\mid p^{i'}$, so it contains $p^iq^j$. The block containing $q^j$ also contains $p^iq^j$. As the two values of $bd$ are positive powers of distinct primes, this contradicts disjointness. A row deletion takes $S$ to $\{n:pn\in S\}$, replacing $a\bbn$ by $(a/\gcd(a,p))\bbn$ for $a=b$ and, if $d$ is finite, $a=bd$. Discarding empty blocks leaves a disjoint union. The column case is similar, so induction applies.
	\end{proof}
	
	\needspace{11\baselineskip}
	\begin{proposition}\label{prop:pqr}
		Let $M=pqr$, where $p,q,r$ are distinct primes, and let $S$ be a union of gcd classes modulo $M$. We write
		$$\mathcal P=S\cap\{p,q,r\},\qquad \mathcal D=S\cap\{pq,pr,qr\}.$$
		Up to a permutation of the primes, $S$ is admissible if and only if the corresponding condition below holds.
		$$\begin{array}{c|c|c}
			\mathcal P&1\notin S&1\in S\\ \hline
			\varnothing&\text{Always}&\text{Never}\\
			\{p\}&pq\in \mathcal D\ \text{or}\ pr\in \mathcal D&\text{Never}\\
			\{p,q\}&|\mathcal D|\geq2&pq\in \mathcal D\\
			\{p,q,r\}&\text{Never}&|\mathcal D|\geq2
		\end{array}$$
		The class of multiples of $M$ may be included or omitted independently. Thus $2(8+3\cdot6+3\cdot8+4)=108$ of the $256$ unions are admissible.
	\end{proposition}
	
	\begin{proof}
		Let $S'=\{m:rm\in S\}$. If the divisors of $pq$ in $S$ are precisely those divisible by a fixed $d\mid pq$, then
		$$S=S(d,r)\sqcup rS',\qquad F_S(x)=[r]_{x^d}F_{S'}(x^r).$$
		If $S$ contains no divisor of $pq$, then $S=rS'$ and $F_S(x)=F_{S'}(x^r)$. In either case, since $r\nmid d$ whenever the block occurs, admissibility reduces to that of $S'$ modulo $pq$. We call this deleting $r$. By Theorem \ref{thm:small}(ii), $S'$ is inadmissible exactly when $r\in S$ and $pr,qr\notin S$.
		
		For sufficiency we first suppose $1\notin S$. If $\mathcal P=\varnothing$, we can delete $r$. For $\mathcal P=\{p\}$ we may assume $pq\in\mathcal D$ and delete $r$ with $d=p$. For $\mathcal P=\{p,q\}$ we may assume $qr\in\mathcal D$. Then we can delete $p$ with $d=q$ since $pq$ or $pr$ belongs to $\mathcal D$.
		
		If $1\in S$, we may permute the primes so that $p,q,pq\in S$ and, if $r\in S$, also $pr\in S$. We can then delete $r$ with $d=1$. All cases give Chen's construction.
		
		Conversely, if $S$ is admissible, then $P=(1-x^M)^{\1_S(M)}F_S$ is a polynomial, binary below degree $M$. By \eqref{eq:finite} the nonnegative exponents of $\Phi_{qr}$ and $\Phi_M$ give
		$$\1_S(p)\leq\1_S(pq)+\1_S(pr),\qquad |\mathcal P|\leq|\mathcal D|+\1_S(1).$$
		For $1\notin S$ this leaves only $|\mathcal P|=|\mathcal D|=3$ to exclude. Here $P=[q]_{x^p}[r]_{x^q}[p]_{x^r}$ has $P(1)=M$ but degree $M-1-(p-1)(q-1)(r-1)<M-1$, a contradiction. This also shows that Proposition \ref{prop:positive} fails for three distinct primes.
		
		We now suppose $1\in S$. If $\mathcal P=\varnothing$, we may assume $p<q<r$. Then $F_S\equiv[p]_x(1-x^q)\pmod{x^{q+1}}$, so the coefficient of $x^q$ is $-1$. If $\mathcal P=\{p\}$, we may assume $q<r$. By \eqref{eq:finite},
		$$F_S(x)\equiv(1-x^r)\frac{[q]_x}{(1-x^{pq})^{\1_S(pq)}}\pmod{x^{r+q}}.$$
		The ones in the fraction occur in blocks of length $q$ starting only at multiples of $pq$. Since $pq\nmid r$, some coefficient of $F_S$ in degrees $r,\ldots,r+q-1$ is negative.
		
		Finally, if $\mathcal P=\{p,q\}$ and $pq\notin S$, then $pr,qr\in S$ and
		$$P(x)\equiv(1-x^{pq})\frac{[r]_x}{(1-x^{pr})(1-x^{qr})}\pmod{x^{pq+r}}.$$
		We write $pq=ru+s$ with $0<s<r$. The coefficient at $x^a$ in the fraction counts representations of $\lfloor a/r\rfloor$ as $pi+qj$, $i,j\in\NN$. Nonnegativity at $pq$ and $pq+r-1$ therefore requires $u,u+1\in\langle p,q\rangle$. But $pq=(r-s)u+s(u+1)$ and the only nonnegative solutions of $pi+qj=pq$ are $(q,0)$ and $(0,p)$. Thus $p$ or $q$ divides both $u$ and $u+1$, a contradiction.
	\end{proof}
	
	For distinct primes $p,q$ we generalize Example \ref{ex:identity36} by considering
	$$S_{p,q}=\{m\in\bbn:q^2\nmid m,\ \gcd(m,p^2q)\ne p\}.$$
	Modulo $p^2q^2$ the rows are $110,010,110$, so \eqref{eq:array} gives $F_E(x)=[q^2]_x\Phi_{pq}(x^p)$. For $(p,q)=(3,2)$ this is $[4]_x(1-x^3+x^6)$ with coefficient $-1$ at $x^4$. For $p=2$ the partition identity extends to all odd $q\geq3$.
	
	\begin{example}\label{ex:odd}
		For any odd integer $q\geq3$, the number of partitions of $n$ into parts $m$ such that $q^2\nmid m$ and $q\mid m$ whenever $m\equiv2\pmod4$ equals the number of partitions of $n$ with multiplicities in
		\begin{align*}
			T={}&\{0\leq u<q^2:u\equiv0,1\pmod4\ \text{or}\ u\geq2q-2\}\\
			&{}\cup\{q^2+u:0\leq u<2q-2,\ u\equiv2,3\pmod4\}.
		\end{align*}
	\end{example}
	\begin{proof}
		Adjoining the multiples of $q^2$ to $S$ gives three disjoint classes of parts, namely the odd integers, $2q$ times the odd integers and the multiples of $4$. We apply Glaisher's bijection separately to the first two classes, first dividing the parts in the second by $2q$. A part $m$ in the first resulting partition contributes one copy of $m$, and in the second it contributes $2q$ copies. Each $4m$ in the third class contributes four copies of $m$. Thus the multiplicities belong to $Y=I_2+2qI_2+4\NN$. This correspondence is bijective since $I_2+2qI_2$ represents each class modulo $4$ once.
		
		The gaps of $Y$ are the integers congruent to $2,3$ modulo $4$ below $2q-2$. Thus $Y=T+q^2\NN$ with unique sums, and $(1-x^{q^2})H_Y=H_T$.
		
		Let $\lambda$ and $\nu$ have parts in $S$ and $q^2\bbn$, respectively. Under this bijection their union corresponds to a partition in which the multiplicity of each $m$ is uniquely of the form $t+q^2z$, where $t\in T$ and $z\in\NN$. We place $t$ copies of $m$ in $\mu$ and $z$ copies of $q^2m$ in $\nu'$. This gives a weight-preserving bijection $F:(\lambda,\nu)\mapsto(\mu,\nu')$.
		
		We now argue by induction on the weight $n$, starting with the empty partition. Let $F(\lambda,\varnothing)=(\mu,\nu')$. If $\nu'=\varnothing$, the image of $\lambda$ is $\mu$. Otherwise $|\mu|=n-|\nu'|<n$, so by induction $\mu$ corresponds to a partition $\lambda'$ with parts in $S$. We then proceed as before with $F(\lambda',\nu')$. Since each step is reversible and the initial pair has no predecessor, no pair can recur. The process therefore terminates, and reversing the steps gives the inverse.
	\end{proof}
	
	For $q=3$ this gives Example \ref{ex:identity36}. No set of parts in Example \ref{ex:odd} is a union of blocks $S(b,d)$. A block containing $1$ has $b=1$, so the absence of $2$ and $q^2$ would give $d\mid2$ and $d\mid q^2$. Every modulus below $36$ is either $1$, a prime power, of the form $p^kq$ or equal to $30$. Thus $36$ is the least modulus for which Chen's construction does not give all the identities.
	
	\section{Numerical sets}\label{sec:num}
	
	For a numerical set $N$ and $s>0$, we have $s\in\Atom{N}$ if and only if $(1-x^s)H_N(x)\geq0$. In this case the Ap\'ery polynomial
	$$\Ap(N,s)(x)=(1-x^s)H_N(x)=\sum_{a\in\mathcal A_s(N)}x^a$$
	has one term in each class modulo $s$, at the least member of $N$ in that class. Hence $H_N(x)/[p]_{x^s}=\Ap(N,s)(x)/(1-x^{ps})$ is binary.
	
	We need to deduce $s\in\Atom{N}$ from the nonnegativity of this quotient. In general a negative coefficient may cancel on division by $1-x^{ps}$ (see the example after Theorem \ref{dg:cancellation}). In Theorem \ref{thm:pkq2}(ii), $N$ is digital. For (iii) with $h<r$ we use Theorem \ref{lc:local}, where the classes modulo $W$ have the form $a_i+WT$ for a fixed digital set $T$.
	
	For $t\geq1$ let $e_r=\min(N\cap(r+t\bbz))$. We call $\sum_{k\geq0}\1_N(e_r+tk)x^k$ the normalized $t$-section of $N$ or $H_N$ at $r$. We also put $F(N)=\max(\bbz\setminus N)$ and $N^*=\{n\in\NN:F(N)-n\notin N\}$. Comparing coefficients gives
	$$(1-x^d)H_{N^*}(x)=\big((1-x^d)H_N(x)\big)^*\qquad(d\geq1).$$
	We call $N$ symmetric if $N=N^*$, or equivalently if $(1-x)H_N(x)$ is reciprocal. For background see \cite{AntokoletzMiller2002,ChenEtAl2023}.
	
	A digital set with positive multipliers $\alpha_i$ prime to $p$ is a set of the form
	$$T=\sum_{i=0}^{m-1}\alpha_i p^i I_p+p^m\NN.$$
	For $m=0$, $T=\NN$. Successive reduction modulo $p$ shows that the digit sums represent each class modulo $p^m$ once. Thus $T$ is numerical and
	$$H_T(x)=\frac{\prod_{i=0}^{m-1}[p]_{x^{\alpha_i p^i}}}{1-x^{p^m}}.$$
	Also $T$ is symmetric since $(1-x)H_T$ is a quotient of reciprocal polynomials. For $T_v$, the identity $\Psi(x)=[p]_{x^q}/[p]_x$ and a comparison of degrees give
	\begin{align}
		H_{T_v}(x)&=\frac1{1-x}\prod_{i:v_i=0}\Psi(x^{p^i}),\label{eq:word}\\
		F(T_v)+1&=(p-1)(q-1)\sum_{i:v_i=0}p^i.\label{eq:frob}
	\end{align}
	In particular $T_0=\langle p,q\rangle$. For numerical semigroups $T$ with $(1-x)H_T$ a product of cyclotomic polynomials see \cite{Ciolan,CiolanSeq}. For such a semigroup in \eqref{eq:finite} the corresponding cyclotomic exponent sequence is $(\1_{m=1}-\mu_S(m))_{m\geq1}$.
	
	For $m>0$ let $a=\alpha_0$ and let $U$ be the digital set with the remaining multipliers. If $s=\rho a+pu$, $0\leq\rho<p$, the digit argument in Section 1 gives
	\begin{equation}\label{dg:atom-test}
		s\in\Atom{T}\quad\Longleftrightarrow\quad
		u\in\Atom{U}\ \text{and}\ (\rho=0\ \text{or}\ u+a\in\Atom{U}).
	\end{equation}
	In particular the test fails for $u<0$.
	
	\begin{lemma}\label{lc:sections}
		Let $N$ be a numerical set and $t\geq1$. Suppose $H_N(x)/[p]_{x^t}$ and $H_{N^*}(x)/[p]_{x^t}$ are nonnegative. Then for $\Gamma=(1-x^t)H_N$ we have
		\begin{equation}\label{lc:support}
			i,j\in\operatorname{supp}\Gamma,\quad i\equiv j\pmod t
			\quad\Longrightarrow\quad i\equiv j\pmod{pt}.
		\end{equation}
		For $C_r=N\cap(r+pt\bbz)$ we have $C_{r+t}=C_r+t$ or $C_{r+t}=C_r+t-pt$.
	\end{lemma}
	\begin{proof}
		Since $\Gamma/(1-x^{pt}),\Gamma^*/(1-x^{pt})\geq0$, the coefficients of $\Gamma$ in each class modulo $pt$ have nonnegative partial sums from either end. If their sum is zero, they all vanish. In each class modulo $t$ the sum is one by telescoping, proving \eqref{lc:support}. Thus in $p-1$ of the $p$ classes $r+t$ above it, $\1_N(n)=\1_N(n-t)$, so $C_{r+t}=C_r+t$. The last translation must be $-(p-1)t$ to close the cycle.
	\end{proof}
	
	\begin{lemma}\label{dg:inheritance}
		Let $N,Y$ be numerical sets with $H_N(x)=[p]_{x^b}H_Y(x^p)$, where $b,t$ are positive integers and $\gcd(bt,p)=1$. With $N_r=N\cap(r+t\bbz)$, suppose $0<s<t$, $p\nmid s$ and
		\begin{equation}\label{dg:eq:sections}
			N_{r+s}=N_r+s-\epsilon_rt,\qquad \epsilon_r\in\{0,1\}
		\end{equation}
		for all $r$ modulo $t$. Then $H_N(x)/[p]_{x^t}$ is binary.
	\end{lemma}
	\begin{proof}
		For $f_r(k)=\1_N(e_r+tk)$, $k\in\bbz$, \eqref{dg:eq:sections} gives $f_{r+s}=f_r$. It suffices to show that $f_r$ is constant on each block $jp,\ldots,jp+p-1$, for then the terms of $H_N$ in class $r$ give $x^{e_r}[p]_{x^t}\sum_{j\geq0}f_r(jp)x^{jpt}$.
		
		Adding $b$ takes $ib+pY$ onto $(i+1)b+pY$ for $0\leq i<p-1$. Thus, with $\Delta_r=(e_r+b-e_{r+b})/t$, we have
		\begin{equation}\label{dg:eq:translations}
			f_r(k)=f_{r+b}(k+\Delta_r)\qquad(e_r+tk\not\equiv-b\pmod p).
		\end{equation}
		One class modulo $p$ is omitted on either side, given on the right by $e_{r+b}+t(k+\Delta_r)\equiv0\pmod p$. Replacing $r$ by $r+s$ leaves both functions unchanged and gives $\Delta_{r+s}-\Delta_r=\epsilon_{r+b}-\epsilon_r$.
		
		Let $D_r=\{k\in\bbz:p\nmid k,\ f_r(k)\ne f_r(k-1)\}$. This set is finite since $f_r$ is eventually one and vanishes at negative integers. We claim
		\begin{equation}\label{dg:eq:sumtranslations}
			D_r\ne\varnothing\quad\Longrightarrow\quad
			D_{r+b}=D_r+\Delta_r+\Delta_{r+s}.
		\end{equation}
		We first consider $s\not\equiv t\pmod p$. Both omissions change since $p$ divides neither $s$ nor $s-t$. If the translations agree, \eqref{dg:eq:translations} holds for every $k$. Both supports start at zero, so the translation is zero.
		
		Otherwise the translations differ by one. A positive translation must omit zero on the right and a negative one must omit zero on the left. Since both omissions change, one translation is zero. Interchanging the functions negates both shifts, so we may assume they are $0,1$. Thus for $f=f_r$, $g=f_{r+b}$,
		$$g(k)=f(k-1)\ \ (p\nmid k),\qquad g(k)=f(k)\ \ (k\not\equiv c\pmod p),$$
		where $c\not\equiv0,-1\pmod p$ since the translation by one omits $0$ on the right and $-1$ on the left. Thus $g(jp)=f(jp)$ and any change within a block of $f$ occurs at $c$, never at the last position. Hence $D_{r+b}=D_r+1$.
		
		We now suppose $s\equiv t\pmod p$ and $D_r\ne\varnothing$. If $\epsilon_r=0$ and $\epsilon_{r+b}=1$, only the left omission changes. Comparing the two translations at common right arguments gives $f_r(k)=f_r(k-1)$ outside a single class modulo $p$, necessarily zero since $f_r(0)\ne f_r(-1)$. This contradicts $D_r\ne\varnothing$.
		
		Thus $\epsilon_i\geq\epsilon_{i+b}$ on the cycle $i=r,r+s,\ldots$ modulo $t$, since $D_i=D_r$. Both sides sum to $s/\gcd(s,t)$ by telescoping $e_{i+s}-e_i=s-\epsilon_i t$ on each cycle. Hence they agree and $\Delta_i$ is constant. Since $s<t$, some $\epsilon_i=0$. At this index both omissions change, giving $\Delta_i=0$ and $f_i=f_{i+b}$ as before. This proves \eqref{dg:eq:sumtranslations}.
		
		Iterating \eqref{dg:eq:sumtranslations} around the cycle of $r$ under addition of $b$ gives $D_r=D_r+2b/\gcd(b,t)$ by telescoping the two sums of translations. This is impossible for a finite nonempty set, so all $D_r$ are empty.
	\end{proof}
	
	\begin{theorem}\label{dg:cancellation}
		Let $t$ be a positive integer prime to $p$, and let $T$ be a digital set with each multiplier less than $t$. Then
		$$\frac{H_T(x)}{[p]_{x^t}}\geq0\quad\Longleftrightarrow\quad t\in\Atom{T}.$$
		In this case the quotient is binary.
	\end{theorem}
	\begin{proof}
		The reverse implication follows from the Ap\'ery polynomial. We prove necessity by induction on the number of digits. The case $T=\NN$ is clear. If $a$ is the first multiplier, we may write
		$$H_T(x)=[p]_{x^a}H_N(x^p),\qquad t=\rho a+pu,\quad 1\leq\rho<p.$$
		Since $T$ is symmetric, Lemma \ref{lc:sections} applies. The classes of $T$ modulo $pt$ are $ja+pN_r$ for $0\leq j<p$, with $N_r=N\cap(r+t\bbz)$. Adding $t$ increases $j$ by $\rho$ modulo $p$ and adds $s=u$ or $u+a$ to the remaining part according as $j+\rho<p$ or $j+\rho\geq p$. Hence for both shifts
		$$N_{r+s}=N_r+s\quad\text{or}\quad N_{r+s}=N_r+s-t.$$
		Taking $r=0$ gives $u\geq0$. Also $u+a=(t+(p-\rho)a)/p<t$ since $a<t$. As $p\nmid a$, some $s\in\{u,u+a\}$ is not divisible by $p$. If $N\ne\NN$, Lemma \ref{dg:inheritance} for this $s$ and the first multiplier of $N$ gives $H_N(x)/[p]_{x^t}\geq0$. By induction $t\in\Atom{N}$, which also holds for $N=\NN$. Hence $N_r+s\subseteq N_{r+s}$ for both shifts. Thus $u,u+a\in\Atom{N}$, and \eqref{dg:atom-test} gives $t\in\Atom{T}$.
	\end{proof}
	
	The bound on the multipliers is essential. For $p=2$, $t=3$ and multipliers $3,1,3$ we have $H_T(x)/(1+x^3)=(1+x^2)(1+x^{12})/(1-x^8)\geq0$, but $3\in T$ and $6\notin T$.
	
	For a numerical set $Y$ we put $B_a(Y)=\{z\in Y:z+a\notin Y\}$. We say that $a,b\geq0$ are compatible in $Y$ if
	$$B_a(Y)\subseteq b+Y,\qquad B_b(Y)\subseteq a+Y.$$
	For a digital set $Y$ with multipliers $\alpha_i\in\{1,q\}$ we put $\omega(Y)=(p-1)\sum_{\alpha_i=1}p^i$, omitting trailing $1$'s since they do not affect $Y$.
	
	\begin{lemma}\label{lc:pair}
		Let $a,b>0$ be compatible in a numerical set $Y$.
		\begin{enumerate}[label=\textup{(\roman*)},leftmargin=*]
			\item We have $a,b\in Y$. If $a\notin\Atom{Y}$, then $b,a+b\notin\Atom{Y}$.
			\item If $a\notin\Atom{Y}$ and $Y$ is digital as above with $\omega(Y)<q$, then either $q\mid a$ and $q\mid b$, or $a,b\leq\omega(Y)$.
		\end{enumerate}
	\end{lemma}
	\begin{proof}
		For (i), $0\notin B_a(Y)\cup B_b(Y)$ gives $a,b\in Y$. If $z=\min B_a(Y)$ exists, then $z-b\in Y$ by compatibility and $z-b+a\in Y$ by minimality. Adding $a+b$ to the first or $b$ to the second gives $z+a\notin Y$.
		
		We prove (ii) by induction on the number of digits. The assertion is clear for $Y=\NN$. If $\alpha$ is the first multiplier, we write
		$$H_Y(x)=[p]_{x^\alpha}H_U(x^p),\quad
		a=\alpha r+ph,\quad b=\alpha s+pk,\qquad 0\leq r,s<p,$$
		where $h,k\in U$. With $\omega'=\omega(U)$ we have $\omega(Y)=p\omega'+(p-1)\1_{\alpha=1}$. The pairs
		$$(h+\alpha\1_{r>0},k),\qquad(h,k+\alpha\1_{s>0})$$
		are compatible in $U$. Indeed, at $\alpha j+pz$, subtraction of $a$ and addition of $b$ change $z$ by $-h-\alpha\1_{j<r}$ and $k+\alpha\1_{j\geq p-s}$, respectively. Thus $B_b(Y)\subseteq a+Y$ at $j=0,p-1$ gives one inclusion for each pair. Symmetry gives the other.
		
		If $h=0$, then $r>0$ and $\alpha\notin\Atom{U}$ by \eqref{dg:atom-test}. For $k>0$ the induction hypothesis applied to $(\alpha,k)$ gives $q\mid k$ if $\alpha=q$ and $k\leq\omega'$ otherwise. This also holds for $k=0$, proving (ii). By symmetry we may now assume $h,k>0$.
		
		Both pairs have a coordinate outside $\Atom{U}$. Indeed, for $rs=0$ this follows from (i) and \eqref{dg:atom-test} applied to the number with digit zero. Otherwise \eqref{dg:atom-test} gives such a coordinate in one pair. By (i) their common sum $h+k+\alpha$ lies outside $\Atom{U}$, which is closed under addition.
		
		If $r=s=0$, the induction hypothesis applies directly to $(h,k)$. Otherwise we may assume $r>0$ by symmetry. For $\alpha=q$, the pair $(h+q,k)$ gives $q\mid h$ and $q\mid k$ since $h+q>\omega'$. For $\alpha=1$, if one pair consisted of multiples of $q$, the other would have a coordinate at least $q>\omega'$. Induction would give $q\mid h$ and $q\mid h+1$. Thus all coordinates are at most $\omega'$, giving $a,b\leq p\omega'+p-1$.
	\end{proof}
	
	\begin{lemma}\label{lc:period}
		Let $t=q^2$ and let $T$ be digital with multipliers in $\{1,q\}$, the first being $q$. If the normalized $t$-sections $V_s$ of $T$ satisfy $V_{s+q}=V_s$ for all $s$, then $t\in\Atom{T}$ and $\omega(T)<q$.
	\end{lemma}
	\begin{proof}
		Let $e_s=\min(T\cap(s+t\bbz))$ and let $D_s$ consist of the least exponents of $V_s$ in the $p$ classes modulo $p$. Adding $q$ takes first digits $0,\ldots,p-2$ onto $1,\ldots,p-1$. Thus translation by $\delta_s=(e_s+q-e_{s+q})/t$ matches $p-1$ whole classes of $V_s$ with classes of $V_{s+q}=V_s$.
		
		For $0\leq j<q$ we have $D_{s+jq}=D_s$ and $\sum_j\delta_{s+jq}=1$. Each nonzero translation gives $p-1$ matches on the $p$ points of $D_s$ and hence a single chain, since there are no cycles. Thus $D_s$ is an arithmetic progression whose difference is the absolute value of each nonzero translation. As their sum is one, some translation is $1$ and $D_s=\{0,\ldots,p-1\}$. The matched classes therefore give $V_s(y)=[p]_y R_s(y^p)$ with $R_s\geq0$. Hence $H_T(x)/[p]_{x^t}\geq0$, giving $t\in\Atom{T}$ by Theorem \ref{dg:cancellation}.
		
		Let $j$ be the last index with multiplier $q$. We write $P=p^j$ and denote the set of digit sums below $j$ by $\mathcal D$. Then $T=\mathcal D+P\langle p,q\rangle$, so $u+t=u'+Ph_u$ for $u\in\mathcal D$, with $u'\in\mathcal D$ and $h_u\in\langle p,q\rangle$. Since $u\mapsto u'$ permutes $\mathcal D$, we have $\sum h_u=t$. Thus $p\nmid h_u$ for some $u$, so $h_u\geq q$. Consequently
		$$qP\leq t+\max\mathcal D=qP+(q-1)(q-\omega(T)).$$
		Equality is impossible since the first multiplier is $q$, so $p\mid\omega(T)$.
	\end{proof}
	
	\begin{theorem}\label{lc:local}
		Let $p,q$ be distinct primes, $t=q^2$, $W=p^\nu$, $\nu\geq1$, and let $U$ be a numerical set with $q,W\in\Atom{U}$ and $\deg\Ap(U,q)<t$. Let $T$ be digital with multipliers in $\{1,q\}$, the first being $q$. Let $N$ be given by
		$$H_N(x)=\Ap(U,W)(x)H_T(x^W).$$
		If $H_N(x)/[p]_{x^t}$ and $H_{N^*}(x)/[p]_{x^t}$ are nonnegative, then $t\in\Atom{N}$.
	\end{theorem}
	\begin{proof}
		We write $A=\Ap(U,W)$, $B=\Ap(U,q)$ and $\Gamma=(1-x^t)H_N$. The exponents of $A$ represent the classes modulo $W$ once, so $N$ is numerical. By Lemma \ref{lc:sections}, \eqref{lc:support} holds and the classes of $N$ modulo $pt$ above a given class modulo $t$ are translates.
		
		Let $V_s$ be the normalized $t$-sections of $T$. For a fixed section $V$ we put $f(x)=\sum_{0\leq s<t,\,V_s=V}x^s$. The normalized $Wt$-sections of $N$ equal to $V$ occur precisely at $u+Ws$ with $u\in\operatorname{supp}A$ and $V_s=V$. Thus the coefficient at $x^c$ in the remainder of $A(x)f(x^W)$ modulo $x^{pt}-1$ counts such sections above $c$ modulo $pt$. Since $pt\mid Wt$, the translation from $c$ to $c+t$ preserves this count. Hence $[p]_{x^t}$ divides the remainder and $\Phi_{pt}(x)\mid A(x)f(x^W)$.
		
		Now $\Phi_{pt}(x)=\Phi_{pq}(x^q)$ cannot divide $B$, since it would divide each of its classes modulo $q$ separately, each a monomial. By $(1-x^q)A=(1-x^W)B$ it cannot divide $A$ either. Raising a primitive $pt$th root to $W$ gives a primitive $t$th root. Thus $\Phi_t(x)=[q]_{x^q}$ divides $f$. Since $\deg f<t$, the quotient has degree less than $q$, so $V_{s+q}=V_s$ for every $s$. Lemma \ref{lc:period} gives $t\in\Atom{T}$ and $\omega(T)<q$.
		
		Indexing modulo $W$, we denote the exponent of $A$ congruent to $iq$ by $a_i$ and write
		$$a_i+q=a_{i+1}+W\gamma_i,\qquad a_i+t=a_{i+q}+W\eta_i.$$
		Since $q\in\Atom{U}$ we have $\gamma_i\geq0$. Summing gives
		$$\eta_i=\sum_{j=0}^{q-1}\gamma_{i+j},\qquad
		\sum_{i=0}^{W-1}\gamma_i=q,\qquad \sum_{i=0}^{W-1}\eta_i=t.$$
		As $N=\bigcup_i(a_i+WT)$, it suffices to show that every $\eta_i\in\Atom{T}$.
		
		The shifts $a=\eta_{i-q}$ and $b=\eta_i$ are compatible in $T$. Indeed, on the progression of difference $t$ centred at $a_i+Wz$ the values of $\1_N$ are
		$$\1_T(z-a),\qquad\1_T(z),\qquad\1_T(z+b).$$
		Neither $010$ nor $101$ can occur, since either gives two terms of $\Gamma$ at distance $t$, contrary to \eqref{lc:support}. Thus $z\in B_b(T)$ implies $z-a\in T$. If $z\in B_a(T)$ and $y=F(T)-z$, then by symmetry $y-a\in T$ and $y\notin T$. Excluding $101$ at $y$ gives $y+b\notin T$, i.e., $z-b\in T$.
		
		Suppose some $\eta_i\notin\Atom{T}$. If all shifts are positive, Lemma \ref{lc:pair}(i) gives $\eta_i\in T\setminus\Atom{T}$ throughout the cycle of addition by $q$ modulo $W$. By (ii), adjacent shifts are both divisible by $q$ or both at most $\omega(T)<q$. These alternatives are disjoint, so one holds throughout. In the latter case $p\mid\eta_i$ for all $i$ since $T$ starts with multiplier $q$, contradicting $\sum\eta_i=t$. Thus $q\mid\eta_i$ for all $i$, giving $q\mid a_i$ since $a_0=0$.
		
		It remains to consider the case $\eta_i=0$ for some $i$. Then $q$ consecutive $\gamma_i$ vanish, so $W>q$. We first show $W<t$. Since $1\notin T$,
		$$\Gamma=J(x)(1-x^W+O(x^{2W})),\qquad J=(1-x^t)H_U=[q]_{x^q}B.$$
		If $W\geq2t$, then $\mathcal J=\operatorname{supp}J$ and $\mathcal J+W$ are disjoint subsets of $\operatorname{supp}\Gamma$ since $\deg J<2t-q$. As $\mathcal J$ represents each class modulo $t$ once, \eqref{lc:support} gives $\mathcal J+W=\mathcal J$ modulo $pt$. Addition of $W$ has order $t$ modulo $pt$, so $\mathcal J$ is a single class modulo $p$, contrary to $0,q\in\mathcal J$.
		
		If $W=t+r$, $0<r<t$, let $b$ be the largest multiple of $q$ below $t-r$ and put $c=b+r$. Then $b,c\in U$ since $q\in\Atom{U}$ and $F(U)=\deg B-q<t-q\leq c<t$. Thus $J$ contains $x^b,x^c$ and omits $x^{c+t}$. As $c+t=b+W<2W$, the coefficients of $\Gamma$ at $c,c+t$ are $1,-1$, contradicting \eqref{lc:support}.
		
		We claim that $0<\eta_i<q$ implies $p\mid\eta_i$. Otherwise $m=\eta_i\notin T$, so $0\in B_m(T)$ and compatibility forces $\eta_{i-q}=\eta_{i+q}=0$. If the block defining $\eta_i$ contains two positive terms, we can split it just before an index $j$ so that each part has positive sum. The adjacent blocks vanish, giving
		$$\underbrace{0,\ldots,0}_{q},\quad
		\underbrace{\gamma_i,\ldots,\gamma_{j-1}}_{\eta_{j-q}},\quad
		\underbrace{\gamma_j,\ldots,\gamma_{i+q-1}}_{\eta_j},\quad
		\underbrace{0,\ldots,0}_{q}.$$
		Thus $\eta_{j-q}$ and $\eta_j$ are positive and add to $m$. By compatibility both belong to $T$ and hence are divisible by $p$, a contradiction.
		
		The block therefore contains a single positive term, say $\gamma_j=m$. The $q$ terms ending at $j$ also sum to $m$, so their $q$ predecessors vanish as well. Hence $\gamma_{j-2q+1}=\cdots=\gamma_{j-1}=0$. Iterating $a_{i+1}=a_i+q$ gives
		$$(2q-1)q\leq a_j\leq\deg A=\deg B+W-q<2t-q,$$
		a contradiction proving the claim.
		
		Now $\eta_i\leq q$ since $W>q$. As $\sum\eta_i=t$, some $\eta_j=q$ by the claim. Thus all positive $\gamma_i$ lie in $q$ consecutive positions, and also in $W-q$ consecutive positions since some $\eta_i=0$. The shorter interval has length at most $q$ and its complement contains at least $q$ consecutive zeros. A cut between two positive terms would therefore count each positive term exactly once in the two adjacent blocks. This gives $\eta_{j-q}+\eta_j=q$ with both summands strictly between $0$ and $q$, contrary to the claim. Hence a single $\gamma_i$ equals $q$, again giving $q\mid a_i$ for every $i$.
		
		In either case $a_i=iq$ for $0\leq i<W$, since $0\leq a_i\leq iq$ and $a_i\equiv iq\pmod{qW}$. Thus $A=[W]_{x^q}$ and $N$ is digital with $\nu$ additional initial multipliers $q$. Theorem \ref{dg:cancellation} gives the result.
	\end{proof}
	
	\section{\texorpdfstring{The modulus $p^kq^2$}{The three-column case}}\label{sec:three}
	
	For $v=v_0\cdots v_{r-1}$ we write $R=p^r$ and $X=I_q+qT_v$. By \eqref{eq:word},
	$$D(x)=(1-x^R)H_X(x)=[R]_x\prod_{v_i=0}\Psi_{i1}.$$
	By \eqref{eq:blocktest}, $D\geq0$ is equivalent to $\mathcal B(v)$. Then $D=\Ap(X,R)$ and \eqref{cl:heads} gives
	\begin{equation}\label{eq:D}
		D(x)=\sum_{u=0}^{R-1}x^{d_u}.
	\end{equation}
	
	\begin{lemma}\label{ba:block}
		Let $V$ be a series with $V(0)=1$ and $[x^j]V=0$ for $1\leq j<q$, $p\nmid j$. Then $D(x)V(x^R)$ is binary if and only if $\mathcal B(v)$ holds and $V$ is binary.
	\end{lemma}
	\begin{proof}
		By \eqref{eq:D} it suffices to deduce $\mathcal B(v)$ from $D(x)V(x^R)\geq0$. Let $K=I_q+qD_v$ and $B_u=\{(a-d_u)/R:a\in K,\ a\equiv u\pmod R\}$. Since $K$ represents the classes modulo $qR$ exactly once, $B_u$ represents those modulo $q$ and $\min B_u=0$. As $X=K+qR\NN$, the terms in class $u$ of the product are
		$$x^{d_u}\frac{\sum_{b\in B_u}y^b}{[q]_y}V(y),\qquad y=x^R.$$
		If $B_u\ne I_q$, its first missing nonnegative integer $\ell$ is less than $q$. The quotient begins with $1-y^\ell$, so $[y^\ell]V\geq1$ and $p\mid\ell$. Complementing the digits gives $\max K-K=K$, so $\max B_u-B_u=B_{\max K-u}$ with subscripts modulo $R$. Thus the initial and final runs in $B_u\ne I_q$ both have lengths divisible by $p$.
		
		We compare $B=B_u$ and $C=B_{u+1}$. Adding one to each element of $K$ in class $u$ except the one congruent to $-1$ modulo $q$ gives
		$$(B\setminus\{b\})+\delta_u=C\setminus\{c\},\qquad
		\delta_u=(d_u+1-d_{u+1})/R.$$
		Since $0,1\in B\cap C$, $|\delta_u|\leq1$. For $\delta_u=0$ either both sets equal $I_q$ or neither does, since replacing one element of $I_q$ by a larger representative gives an isolated maximum. For $\delta_u=1$ we have $c=0$ and $b\equiv-1\pmod q$. If $B\ne I_q$, then $b$ lies beyond its initial run. The initial run of $C$ is one longer, forcing $C=I_q$. But then $B=I_{q-1}\cup\{b\}$ with $b>q-1$, again impossible. Thus $B=C=I_q$. The case $\delta_u=-1$ follows by interchanging $B,C$. Since $\sum_u\delta_u=1$, all $B_u=I_q$, giving \eqref{eq:D}.
	\end{proof}
	
	By \eqref{eq:array}, the rows $(1,v_i,1)$, $0\leq i<r$, followed by $000$ give the series $D$. If $\mathcal B(v)$ holds, this array is admissible. Theorem \ref{fd:propagation} applied to column zero gives $q\leq p^{r-1-i}$ for $v_i=0$. By coprimality,
	\begin{equation}\label{eq:Bbound}
		v_i=0\quad\Longrightarrow\quad q<p^{r-1-i}.
	\end{equation}
	
	\begin{lemma}\label{lem:interval}
		Let $0\leq h<r$, $L=p^hq^2$. If $\mathcal B(v)$ holds and $v_h=\cdots=v_{r-1}=1$, then
		$$\{\lambda_u:0\leq u<R\}=\{\lambda_-,\lambda_-+1,\ldots,\lambda_+\},\qquad
		\lambda_+-\lambda_-\leq q.$$
	\end{lemma}
	\begin{proof}
		The members of $X$ in class $u$ are $d_u+R\NN$. Hence $L-jR\in\Atom{X}$ if and only if $d_u+L\geq d_{u+L}+jR$ for every $u$. Reversing the inequality tests $jR-L\in\Atom{X}$. Thus $\lambda_-=\min_u\lambda_u$ and $\lambda_+=\max_u\lambda_u$. To bound these endpoints, we note that $T_v=T_{v_0\cdots v_{h-1}}$, so $p^hq\in\Atom{X}$. For $m=\lfloor L/(qR)\rfloor$ both $L-mqR$ and $(m+1)qR-L$ are nonnegative multiples of $p^hq$, so
		$$mq\leq\lambda_-\leq\lambda_+\leq(m+1)q.$$
		
		By the proof of Lemma \ref{ba:block} with $V=1$, $|\delta_u|\leq1$. If $\delta_u=1$, the pair $(\1_X(a-1),\1_X(a))$ equals $(0,1)$ at $a=d_{u+1}$. If $\delta_u=-1$, it equals $(1,0)$ at $a=d_u+1$. In either case $q\mid a$ since $X=I_q+qT_v$, and $a\equiv u+1\pmod R$. Thus the changes for $u$ and $u+L$, if both occur, lie in the same class modulo $p^hq$. Both coordinates are nondecreasing along this class, so the signs cannot be opposite. Hence $|\lambda_{u+1}-\lambda_u|=|\delta_{u+L}-\delta_u|\leq1$, proving the assertion.
	\end{proof}
	
	The criterion in Theorem \ref{thm:pkq2} requires $O(kq\log(q+1))$ arithmetic operations, excluding the enumeration of $T$. We compute the powers of $p$ and the inverse of $q$ modulo $p$ once. By recording the next zero and last descent in each column from the bottom up, we perform the deletions and find $h,r$ in $O(k)$ operations altogether. Each test of $\mathcal B(v)$ costs $O(q)$ per digit, and the rows tested are then deleted unless we stop.
	
	In the last step, monotonicity allows us to find the two endpoints by binary search. In \eqref{eq:criterion} we can test all the integers simultaneously. If the current integers lie in an interval of length $D$, the next ones lie in an interval of length at most $(D+2(p-1)q)/p$, since each replacement satisfies $|pu'-s|\leq(p-1)q$. As $D\leq q$ initially, the length stays below $2q$. Thus we can remove repetitions by marking positions in $O(q)$ operations per digit.
	
	\begin{lemma}\label{lem:common}
		Let $E$ have last row $110$ with $h<n$, and let $L=p^hq^2$. If $E$ is admissible, then for some numerical set $N$,
		\begin{equation}\label{eq:need}
			H=H_N,\qquad H_N(x)/[p]_{x^L}\geq0.
		\end{equation}
		If $H=H_N$ and $L\in\Atom{N}$, then $E$ is admissible with $T$ given by \eqref{eq:mult}.
	\end{lemma}
	\begin{proof}
		For admissible $E$, Proposition \ref{prop:positive} gives \eqref{eq:need} since $[p]_{x^L}$ occurs in $Q$ and the coefficients of $H$ are one from degree $\deg C$ onwards. Conversely, by \eqref{eq:completion},
		$$F_E(x)=\Ap(N,L)(x)\prod_{\substack{h<i<n\\c_i=1}}[p]_{x^{p^iq^2}}.$$
		The first factor represents each class modulo $L$ once and the second has distinct exponents divisible by $L$. Hence $F_E$ is binary with support \eqref{eq:mult}.
	\end{proof}
	
	\begin{proof}[Proof of Theorem \ref{thm:pkq2}]
		By Proposition \ref{prop:delete} we may assume $E$ is reduced. A first row $100$ would force the first column to consist of ones by Theorem \ref{fd:propagation}, proving (i).
		
		In (ii) the same theorem forces $b_0=\cdots=b_n=1$. Then $H=H_{T_z}$ by \eqref{eq:word}, where $z=a_0\cdots a_{n-1}$. For $a_n=1$ the result follows from Lemma \ref{lem:common} and Theorem \ref{dg:cancellation} with $t=L=q^2$.
		
		It remains to exclude an admissible $E$ ending in $010$. Since the first column cannot be deleted, $a_s=1$ for some $s<n$. By the Chinese remainder theorem there is a positive multiple $m$ of $q^2$ with $m\equiv p^s\pmod{p^n}$. For $K>n$ with $p^K>\max(m,\deg F_E)$, we extend $E$ by repeating $010$ through row $K-1$ and adjoining $110$ as row $K$. By \eqref{eq:array} the new series $[q]_{x^{p^K}}F_E(x)$ is binary. The preceding case gives $q^2\in\Atom{T_{z'}}$, where $z'$ is $z$ followed by $K-n$ zeros. Hence $m\in T_{z'}$. Its first $n$ digits in \eqref{eq:digits} contribute exactly $p^s$ by uniqueness modulo $p^n$. The remaining digits contribute multiples of $q$ and $m<p^K$, contradicting $q\mid m$.
		
		In (iii) $r$ exists since the first column starts with one and cannot be deleted. If $h\geq r$, let $E'$ consist of rows $r,\ldots,n$. Since $a_i=c_i=1$ for $i<r$, \eqref{eq:array} gives $F_E(x)=D(x)F_{E'}(x^R)$. As $a_r=0$, the exponents below $q$ in $F_{E'}$ are multiples of $p$. Lemma \ref{ba:block} proves the criterion and \eqref{eq:D} gives $T=\{d_0,\ldots,d_{R-1}\}+RT'$ for the multiplicity set $T'$ of $E'$.
		
		We now consider $h<r$. By Theorem \ref{fd:propagation} row $h$ must be $110$ since $100$ contradicts $a_r=0$. Thus $b_h=\cdots=b_n=a_n=1$. Under these conditions $r<n$. With $Y=T_w$, \eqref{eq:completion} and \eqref{eq:word} give $H(x)=D(x)H_Y(x^R)$. Since the first multiplier of $Y$ is $q$, the necessity of $\mathcal B(v)$ follows from Lemmas \ref{lem:common} and \ref{ba:block}. If it holds, \eqref{eq:D} gives
		$$H=H_N,\qquad N=\bigcup_{u=0}^{R-1}(d_u+RY).$$
		As $d_u+Rz+L=d_{u+L}+R(z+\lambda_u)$, \eqref{cl:carries} is equivalent to $L\in\Atom{N}$, proving sufficiency by Lemma \ref{lem:common}.
		
		To prove necessity, we start from \eqref{eq:need} and put $P=p^h$, $W=R/P$, $t=q^2$ and $v'=b_0\cdots b_{h-1}$. Since $T_v=T_{v'}$,
		$$K(x)=(1-x^{Pq})H_X(x)=[q]_x\sum_{a\in D_{v'}}x^{qa}
		=\sum_{j=0}^{P-1}x^{e_j}B_j(x^P),$$
		where $e_j\equiv j\pmod P$ and $B_j(0)=1$. The exponents of $K$ represent the classes modulo $Pq$ exactly once and $\deg K\leq q-1+q^2(P-1)<Pt$. We denote the normalized $P$-sections at $j$ of $H_X,H_N$ by $H_{X_j},H_{N_j}$, respectively. Then $H_{X_j}(y)=B_j(y)/(1-y^q)$ with $B_j=\Ap(X_j,q)$ of degree less than $t$. Since $R\in\Atom{X}$, we also have $W\in\Atom{X_j}$. Taking sections in \eqref{eq:need} gives
		$$H_{N_j}(y)=\Ap(X_j,W)(y)H_Y(y^W),\qquad H_{N_j}(y)/[p]_{y^t}\geq0.$$
		By reciprocity of $K$, $B_{j'}=B_j^*$ for some $j'$. Since $Y$ is symmetric,
		$$(1-y^t)H_{N_j}(y)=[q]_{y^q}B_j(y)(1-y^W)H_Y(y^W)$$
		gives $N_{j'}=N_j^*$. The two sections therefore satisfy both inequalities of Theorem \ref{lc:local}, giving $t\in\Atom{N_j}$ for every $j$. Hence $L=Pt\in\Atom{N}$.
	\end{proof}
	
	\begin{corollary}\label{cor:extreme}
		Let $E$ be a reduced array obtained from a modulus $p^kq^2$.
		\begin{enumerate}[label=\textup{(\roman*)},leftmargin=*]
			\item If $q>p^k$, then $E$ is admissible if and only if its first row is $010$ or $110$ and $b_0=\cdots=b_n=a_n=1$.
			\item If $p>q$, an admissible $E$ must begin with $101$ and have $h\geq r$. If $p>q(q-1)$, then $\mathcal B(v)$ in Theorem \ref{thm:pkq2}\textup{(iii)} is equivalent to $b_{r-1}=1$.
		\end{enumerate}
	\end{corollary}
	\begin{proof}
		A first row $101$ requires $q<p^{r-1}$ by \eqref{eq:Bbound}, impossible in (i). For $z=a_0\cdots a_{n-1}$, \eqref{eq:frob} gives $F(T_z)+1\leq(q-1)(p^n-1)<q^2$. Hence $q^2\in\Atom{T_z}$.
		
		In (ii) a row $110$ followed later by $a_i=0$ is impossible by Theorem \ref{fd:propagation}. This excludes $101$ with $h<r$ by taking row $h$. For initial row $010$ or $110$ the first column has a descent, say $a_s=1$, $a_{s+1}=0$. We may set $c_s=0$ by Theorem \ref{thm:pkq2}(ii), giving the same contradiction. Finally \eqref{eq:Bbound} requires $b_{r-1}=1$. Conversely for $b_{r-1}=1$, $p>q(q-1)$ we obtain $\mathcal B(v)$ from $F(T_v)+1\leq(q-1)(p^{r-1}-1)<\lfloor p^r/q\rfloor$.
	\end{proof}
	
	Let $A_m$ count the admissible arrays with $m$ rows and three columns, $Z_m$ those with $a_0=0$, and $c_r$ the words $v$ of length $r\geq2$ with $v_0=0$ satisfying $\mathcal B(v)$. Among the reduced admissible arrays in Theorem \ref{thm:pkq2}, let $D_m$ count those in (ii) and those in (iii) with $h<r$. Of these, $E_m$ begin with $010$. We count each reduced array twice, once for each value of the lower right entry. With $A_0=1$ and $D_1=E_1=0$, we have for $m\geq1$
	\begin{align*}
		Z_m&=3A_{m-1}+m2^{m-1}+E_m,\\
		A_m&=4A_{m-1}+4\cdot3^{m-1}+(m-1)2^{m-1}
		+D_m+\sum_{r=2}^{m-1}c_r Z_{m-r}.
	\end{align*}
	Indeed, $Z_1=4$, $A_1=8$. For $m\geq2$ a weakly increasing first row gives the first term in each equation. If the first row is $010$ and the first column is weakly increasing, the middle column consists of ones and the last is arbitrary below the first entry, giving $m2^{m-1}$ choices. If the first column consists of ones, its deletion changes the first rows $100,101,110$ to $00,01,10$, respectively. The two-column counts give $2\cdot3^{m-1}-2^{m-1}$ choices for each of the first two and $2^{m-1}$ for the third. Finally, for $101$ with $h\geq r$, deleting the rows $(1,v_i,1)$ leaves an array beginning with a zero, giving the sum.
	
	By Proposition \ref{prop:blocks}, omitting $D_m$ and the sum at each step counts the arrays from Chen's construction. Their number is
	$$\frac{11\cdot4^m-(m+1)2^m}{2}-4\cdot3^m.$$
	For $q>p^k$ and $m\leq k+1$, Corollary \ref{cor:extreme} gives $c_r=0$ for $2\leq r<m$ and $D_m=(2^{m-1}-m)2^{m-1}$ since the first column ends in one and has a descent. Thus $A_{k+1}=(k+19)4^k-12\cdot3^k+2^k$.
	
	For $p>q(q-1)$ we have $D_m=E_m=0$ and $c_r=2^{r-2}$. Summing gives
	$$\sum_{m\geq0} A_m x^m=\frac{(1-x)(1-3x+x^2)}{(1-2x)^2(1-3x)(1-5x+3x^2)}.$$
	Partial fractions give
	$$9 A_m=\sum_{\epsilon=\pm1}\left(17+\epsilon\frac{61}{\sqrt{13}}\right)
	\left(\frac{5+\epsilon\sqrt{13}}2\right)^m-(3m+7)2^m-18\cdot3^m.$$
	
	For fixed $p,q$ we put $C(x)=\sum_{r\geq2}c_rx^r$. We have $E_m\leq D_m=O(4^m)$. Indeed, $010,110$ fix the middle column, while $101$ with $h<r$ gives at most $2^{m-r}2^h2^{m-h}$ choices for the three columns and $\sum_{r\geq1}r2^{-r}<\infty$. Hence
	$$\sum_{m\geq0}A_mx^m=\frac{G(x)}{1-4x-3xC(x)},$$
	where $G$ is analytic for $|x|<1/4$ with nonnegative coefficients and $G(0)=1$. Since $c_r\leq2^{r-1}$ and $T_{01\cdots1}=\langle p,q\rangle$ gives $c_r\geq1$ for all large $r$, the denominator has negative derivative and changes sign on $[0,1/4]$. By equality in the triangle inequality its simple zero $\rho\in(0,1/4)$ is its only zero in $|x|\leq\rho$. Subtracting the principal part gives
	$$A_m\sim\frac{G(\rho)\rho^{-m}}{1+3\rho^2C'(\rho)}.$$
	Thus the proportion covered by Chen's construction decays exponentially.
	
	\begin{example}\label{ex:square}
		Let $M=p^2q^2$ with $p<q$. Outside Chen's construction the only possible admissible sets are $S_{p,q}$ and the three sets obtained by adjoining either or both of $\mathcal O_{M,pq^2}$ and $\mathcal O_{M,M}$. Each is admissible if and only if
		$$\lfloor q^2/p\rfloor,\ \lceil q^2/p\rceil\in\langle p,q\rangle.$$
		Indeed, after one deletion the modulus is $pq^2$ or $p^2q$, so Theorem \ref{thm:small} and Proposition \ref{prop:blocks} apply. If neither deletion is possible, we may assume by Lemma \ref{fd:corner} that the last entry is zero. A first row $101$ requires $q<p^{r-1}\leq p$ by \eqref{eq:Bbound}. Thus Theorem \ref{thm:pkq2} leaves only $110,01\delta,110$ with $\delta=0,1$. Neither deletion is possible and the test is $q^2\in\Atom{T_{10}}$. Since $T_{10}=I_p+p\langle p,q\rangle$, \eqref{dg:atom-test} gives the assertion. For $(p,q)=(5,7)$ it fails since $9\notin\langle5,7\rangle$. For $(5,19)$ it holds since $72=3\cdot5+3\cdot19$ and $73=7\cdot5+2\cdot19$.
	\end{example}
	
	\section{Concluding remarks}
	
	For composite $p$ or $q$ a single entry may combine several gcd classes. The same criteria apply to the sets so obtained.
	
	\begin{proposition}\label{prop:coprime}
		Let $p,q\geq2$ be relatively prime, $k\geq1$, $\ell\in\{0,1,2\}$ and $M=p^kq^\ell$. For a binary array $E$, let $\1_S(m)=e_{ij}$, where
		$$i=\max\{0\leq a\leq k:p^a\mid m\},\qquad j=\max\{0\leq b\leq\ell:q^b\mid m\}.$$
		Then Theorems \ref{thm:small} and \ref{thm:pkq2} give the criteria for $S$.
	\end{proposition}
	\begin{proof}
		The array arguments in Section \ref{sec:periodic} already apply to these bases. With $\Psi$ in place of $\Phi_{pq}$ the only step requiring primality in Sections \ref{sec:num} and \ref{sec:three} is the deduction of $V_{s+q}=V_s$ in Theorem \ref{lc:local}.
		
		Using the notation at the end of the proof of Theorem \ref{thm:pkq2}, we write $A_j=\Ap(X_j,W)$. Thus $D(x)=\sum_{j<P}x^{e_j}A_j(x^P)$. For a fixed normalized $t$-section $V$ of $Y$, the polynomial $f(x)=\sum_{0\leq s<t,\,V_s=V}x^s$ is independent of $j$. Counting classes as in Theorem \ref{lc:local} gives $[p]_{x^t}\mid A_j(x)f(x^W)$ for every $j$.
		
		For $d\mid t$, $d\nmid q$, let $\zeta$ have order $Ppd$. Then $\zeta^{Pt}$ has order $p$, so multiplying by $\zeta^{e_j}$ and summing at $x=\zeta^P$ gives $D(\zeta)f(\zeta^R)=0$. But
		$$D(\zeta)=[R]_\zeta\prod_{v_i=0}\Psi(\zeta^{qp^i})\ne0.$$
		Indeed, $\zeta^R$ has order $d>1$ and every $i$ in the product satisfies $i<h$. Thus the order of $\zeta^{qp^i}$ is divisible by $p^{h+1-i}>p$ and cannot divide $pq$. As $\zeta$ varies, $\zeta^R$ runs through the primitive $d$th roots, giving $\prod_{d\mid t,\,d\nmid q}\Phi_d(x)=[q]_{x^q}\mid f(x)$. This proves $V_{s+q}=V_s$ as before. The rest uses only coprimality.
	\end{proof}
	
	\begin{remark}\label{rem:q3}
		For four columns, \eqref{eq:need} need no longer imply $L\in\Atom{N}$. For instance, the array with rows $1100,1111,0100,1110$ modulo $M=2^3\cdot3^3=216$ has $h=0$ and $L=27$. By \eqref{eq:array} and \eqref{eq:completion},
		\begin{align*}
			F_E(x)&=[3]_{x^{72}}(1+x^{18})\big((1+x^{13})[4]_x+x^8\big),\\
			H_N(x)=H(x)&=\frac{(1+x^{27})(1+x^{108})}{1-x^{216}}F_E(x).
		\end{align*}
		Thus $F_E$ is binary and $H_N(x)/(1+x^{27})\geq0$, but $27\in N$ and $54\notin N$.
	\end{remark}
	
	\renewcommand{\bibfont}{\small}
	\setlength{\bibsep}{2pt plus 0.5pt minus 1.5pt}

\end{document}